\documentclass[a4paper,10pt]{article}
\usepackage{hyperref}
\usepackage{paper-en}

\def\thetitle{A solution to Ambrose's problem}
\def\theauthors{Alexander Lytchak and Anton Petrunin}

\hypersetup{colorlinks=true,
citecolor=black,
linkcolor=black,
anchorcolor=black,
filecolor=black,
menucolor=black,
urlcolor=black,
pdftitle={\thetitle},
pdfauthor={\theauthors}}

\begin{document}

\title{\thetitle}
\author{\theauthors}
\date{}
\maketitle

\begin{abstract}
We present
a solution to Ambrose's problem of recovering a Riemannian manifold using radial data from a single point.
The proof is based on rolling one manifold on another.
\end{abstract}

\section{Introduction}

\begin{thm}{Theorem}\label{thm:ambrose+}
Let $M$ and $\tilde M$ be complete simply connected smooth Riemannian $n$-manifolds,
and let $\iota\colon \T_pM\to\T_{\tilde p}\tilde M$ be a linear isometry between tangent spaces at $p\in M$ and $\tilde p\in\tilde M$ such that the pullbacks of the metrics by
$\exp_p$ and $\exp_{\tilde p}\circ \iota$ coincide;
that is,
\[\exp_p^*g=(\exp_{\tilde p}\circ \iota)^*\tilde g,\]
where $g$ and $\tilde g$ are the Riemannian metrics on $M$ and $\tilde M$, respectively.
Then $\exp_p\mathsc v\mapsto (\exp_{\tilde p}\circ \iota)\mathsc v$ defines an isometry $M\to\tilde M$.

\end{thm}

This answers a question posed by Warren Ambrose \cite{ambrose1956}.
He phrased the question in terms of the curvature tensors transported back to $p$ and $\tilde p$ along corresponding geodesics.
The problem was settled in dimension 2, for analytic metrics, and for generic metrics; see \cite{hebda1994, hebda2010, itoh, ardoy} and the references therein.

We tried to solve it for several years and advertised it by word of mouth and in print \cite{petrunin2026},
but it was solved by AI (GPT-6.3 Astra).
We have tried to write up the proof with as much care and affection as if it were our own.

\section{Rolling manifold}\label{sec:rolling-space}

The following construction was the main missing ingredient in our attempts to solve the problem.
It already appears implicitly in the work of Warren Ambrose \cite[p.~354]{ambrose1956}.
A detailed description of the rolling manifold and its connection is given by Erlend Grong \cite[Sections 3.1--3.2]{grong2016}.

Given two complete oriented Riemannian $n$-manifolds $M$ and $\tilde M$, consider their \emph{rolling manifold}, say $\bm{M}$, of all triples
$\bm{p}=(p,\tilde p, \iota)$, where $p\in M$, $\tilde p\in \tilde M$ and $\iota$ is an orientation-preserving  linear isometry $\T_p\to \T_{\tilde p}$.
(If one manifold is a sphere and the other is the plane, then the rolling manifold is exactly the space of positions of a ball on the plane.)

Choose a point $\bm{p}=(p,\tilde p, \iota)\in \bm{M}$.
Let $\gamma(t)=\exp_p(t\cdot\mathsc v)$ be a geodesic in $(M,g)$ and $\tilde\gamma(t)=\exp_{\tilde p}(t\cdot\iota(\mathsc v))$ be the corresponding geodesic in $(\tilde M,\tilde g)$.
Denote by $\tau_t$ and $\tilde \tau_t$ the parallel translations along $\gamma$ and $\tilde\gamma$ from $0$ to $t$.
The curve $\bm{\gamma}$ in $\bm{M}$ defined by $\bm{\gamma}\colon t\mapsto (\gamma(t),\tilde\gamma(t),\tilde \tau_t\circ \iota\circ\tau_t^{-1})$ will be called a \emph{rolling} along~$\gamma$.
This defines rolling along broken geodesics, one leg at a time.
Furthermore, rolling can be naturally extended to piecewise smooth curves in $M$.

The rolling manifold $\bm{M}$ comes with a natural projection $\pi\colon \bm{M}\to M$, so $\bm{M}$ bundles over $M$ with the oriented orthonormal frame bundle over $\tilde M$ as fiber.
Let us equip this bundle with an Ehresmann connection by declaring that all rollings are horizontal.
The theorem will follow from the next proposition.

\begin{thm}{Key proposition}\label{prop:horizontal-section}
Let $\pi\colon \bm{M}\to M$ be a smooth fiber bundle
with an Ehresmann connection over a complete simply connected Riemannian manifold~$M$.
Assume there is a point $\bm{p}\in \bm{M}$ such that every geodesic starting at $p=\pi(\bm{p})$ admits a horizontal lift starting at $\bm{p}$.
Assume also that the curvature of the connection vanishes along every such lift.
Then there is a unique horizontal section thru $\bm{p}$.
\end{thm}

\section{Proofs}

\parbf{Proof of \ref{thm:ambrose+} modulo \ref{prop:horizontal-section}.}
Choose orientations on $M$ and $\tilde M$ that agree with~$\iota$.
Note that local horizontal sections in their rolling manifold $\bm{M}$ are precisely the maps
\[x\mapsto(x,f(x),d_xf)\]
for orientation-preserving local isometries $f$.

Let $\bm{\gamma}$ be a rolling from $\bm{p}=(p,\tilde p,\iota)$ along a geodesic $\gamma$ starting at $p$, and let $\tilde\gamma$ be the corresponding geodesic in $\tilde M$.
Let $t$ be a nonconjugate time of $\gamma$;
that is, all vectors $\mathsc j(t)$ span the whole $\T_{\gamma(t)}$;
here $\mathsc j$ denotes a Jacobi field along $\gamma$ with $\mathsc j(0)=0$.
The metric identity in \ref{thm:ambrose+} gives a local isometry $f_t$ that maps $\gamma(t)$ to $\tilde \gamma(t)$.
The differentials $d_{\gamma(t)}f_t$ are parallel along $\gamma$ between conjugate times.
At each conjugate time the two one-sided limits agree.
Indeed, as $\mathsc j$ varies, the vectors $\mathsc j(t)$ and $\mathsc j'(t)$ span $\T_{\gamma(t)}$, and both limits send these vectors to the corresponding ones along $\tilde \gamma$.

At each nonconjugate time the rolling lies on a local horizontal section.
By continuity, the curvature vanishes along the entire $\bm{\gamma}$.
By \ref{prop:horizontal-section} we get a local isometry $M\to\tilde M$ with the prescribed initial data.
It is a covering by completeness and hence an isometry.
\qeds

\parbf{Proof of \ref{prop:horizontal-section}.} \textit{The first missing point.}
Choose a geodesic $\gamma(t)=\exp_p(t\cdot\mathsc v)$ that starts at $p$;
let $\bm{\gamma}$ be its horizontal lift starting at $\bm{p}$.
Set $\bm{\exp}_{\bm{p}}(\mathsc v)=\bm{\gamma}(1)$, so $\pi\circ \bm{\exp}_{\bm{p}}=\exp_p$.

Note that $\bm{\exp}_{\bm{p}}$ is horizontal;
the argument is similar to the usual proof of the Gauss lemma.
Indeed, consider the map
\[\bm{\varphi}\colon(s,t)\mapsto \bm{\exp}_{\bm{p}}(t\cdot (\mathsc v+s\mathsc w)).\]
By construction, $\partial_t\bm{\varphi}$ is horizontal.
Let $\mathsc{\bfseries z}$ be the vertical component of $\partial_s\bm{\varphi}$, so $\partial_s\bm{\varphi}-\mathsc{\bfseries z}$ is horizontal.
Note that
\[0=[\partial_t\bm{\varphi},\partial_s\bm{\varphi}]=[\partial_t\bm{\varphi},\partial_s\bm{\varphi}-\mathsc{\bfseries z}]+\partial_t\mathsc{\bfseries z},\]
where the last derivative is taken with respect to the horizontal shift.
Since curvature vanishes, so does $[\partial_t\bm{\varphi},\partial_s\bm{\varphi}-\mathsc{\bfseries z}]$.
It remains to note that $\mathsc{\bfseries z}$ vanishes at $t=0$.

In particular, $\bm{\exp}_{\bm{p}}$ defines a horizontal section near $p$.
Glue the images of all local horizontal sections wherever they meet;
let $\bm{\Sigma}$ be the component of $\bm{p}$.
This makes sense since two such sections that meet agree locally.
Equip $\bm{\Sigma}$ with the pullback metric from $M$ along $\pi$.

We can assume that $\bm{\Sigma}$ is not complete.
Otherwise $\pi|_{\bm{\Sigma}}$ is a covering $\bm{\Sigma}\to M$, which has to be an isometry, and we are done.

Among all unit-speed geodesics in $\bm{\Sigma}$ starting at~$\bm{p}$, choose one, say $\bm{\gamma}\colon t\z\mapsto \bm{\exp}_{\bm{p}}(t\cdot \mathsc u)$, with the shortest lifetime, say~$T$.
This is possible by compactness of the unit sphere and lower semicontinuity of the lifetime.
Let $\gamma=\pi\circ\bm{\gamma}$; it is a geodesic in $M$.

Our geodesic stops in $\bm{\Sigma}$, but in $\bm{M}$ it has an endpoint, say $\bm{q}=\bm{\gamma}(T)$.
No local horizontal section can pass thru~$\bm{q}$;
otherwise it would agree with $\bm{\Sigma}$ at $\bm{\gamma}(t)$ for $t\approx T$;
so $\bm{\gamma}$ would extend past $T$ in $\bm{\Sigma}$.
We are going to construct a local horizontal section thru $\bm{q}$ and arrive at a contradiction.

\parit{A short detour.}
Set $q=\pi(\bm{q})$.
Lift short geodesics from $q$ horizontally starting at $\bm{q}$.
Their endpoints define a section, say $\bm{\sigma}$, near $q$.
We have to show that $\bm{\sigma}$ is horizontal.

By the Hopf--Rinow argument, the closed balls $\cB(\bm{p},T-s)_{\bm{\Sigma}}$ in $\bm{\Sigma}$ are compact for $s>0$.
Thus the following set
\[Y=\set{y\in\cB(q,2\cdot s)_M}{\bm{\sigma}(y)\in\cB(\bm{p},T-s)_{\bm{\Sigma}}}\]
is compact for some small $s>0$.

\begin{figure}[b!]
\centering
\includegraphics{mppics/pic-10}
\end{figure}

For each $y\in Y$, the ball $\oB(y,s)_M$ lifts horizontally to $\bm{\Sigma}$;
in particular, each radius of $\oB(y,s)_M$ can be lifted starting from $\bm{\sigma}(y)$ to $\bm{\Sigma}$.
Note that $q\notin \oB(y,s)_M$; otherwise its lift would contain $\bm{q}$.
Since $\gamma(T-s)\in Y$, we get $\dist_Yq=s$.
If $|q-y|_M=s$, then our horizontal section extends continuously to $q$ with value~$\bm{q}$.
By convexity, it lifts the segments from $q$ in $\oB(y,s)_M$ and hence agrees with $\bm{\sigma}$ there.

Now take $z$ close to $q$ and let $y\in Y$ be a nearest point to $z$.
By compactness, $\bm{\sigma}$ is horizontal near $y$.
Set $\bm{y}=\bm{\sigma}(y)$.

Note that $|\bm{p}-\bm{y}|_{\bm{\Sigma}}=T-s$.
The horizontal lift of $[yz]_M$ from $\bm{y}$ continues a radial lift from $\bm{p}$; otherwise we could decrease both $|\bm{p}-\bm{\sigma}(y)|_{\bm{\Sigma}}$ and $|y-z|_M$.

Go from $q$ to $z$ directly or via $y$.
Lift both paths horizontally from $\bm{q}$.
The curvature vanishes along the lift of $[yz]_M$ since it is radial.
It remains to show that the two lifts have the same endpoint.

\parit{Closing the triangle.}
Choose a small $\varepsilon>0$ so that $\bm{\sigma}$ is horizontal near every $y\in Y$ with $|q-y|_M\leqslant s+\varepsilon$.
This is possible by compactness.

Consider the set $D$ swept out by all paths of length at most $s+\varepsilon$ from $q$ to~$Y$.
Note that $D$ is a compact neighborhood of $q$.

Fix local coordinates near $q\in M$ and $\bm{q}\in\bm{M}$.
Let $K$ be the maximum of the norm of the curvature on $\bm{\sigma}(D)$ and suppose it is attained at $\bm{\sigma}(z)$.

Take a nearest point $y\in Y$ to $z$.
Since $|q-y|_M\leqslant s+\varepsilon$, we can use the detour constructed above.
Note that for any $w\in[yz]_M$ the broken line $qwy$ has length at most $s+\varepsilon$.
In particular, $[qw]_M\subset D$.

Slide $w$ from $y$ to $z$ along $[yz]_M$.
Lift the broken line $qwz$ horizontally from $\bm{q}$ and watch its endpoint in the fiber over $z$.

We claim that the endpoint traces a curve of length at most $C\cdot s^2\cdot K$.
Indeed, its velocity is given, up to sign, by the integral of the curvature applied to the velocity and the variation field of the broken line.
Each value is carried to the endpoint by the differential of the remaining horizontal transport.
These differentials are uniformly bounded by smooth dependence on the endpoints of short segments.

The swept area is bounded by $C\cdot s^2$ for some constant $C$.
Indeed, the side $[qw]_M$ sweeps a cone over $[yz]_M$ in normal coordinates at $q$ and $[wz]_M\subset [yz]_M$ sweeps no area.
Since $[qw]_M$ lifts into $\bm{\sigma}(D)$, the claim follows.

The norm of the curvature at the moving endpoint changes from $0$ to $K$.
Thus
\[K\leqslant C\cdot L\cdot  s^2\cdot K,\]
where $L$ is a Lipschitz constant for the norm of the curvature near $\bm{q}$.
Both constants are independent of $s$ and $\varepsilon$.
Thus $K=0$ for small~$s$.

So the endpoint stays fixed for any $z\in D$.
As in the case of $\bm{\exp}_{\bm{p}}$, the vanishing of the curvature on $\bm{\sigma}(D)$ implies that $\bm{\sigma}$ is horizontal near $q$.
This contradicts the choice of $\bm{q}$ and proves \ref{prop:horizontal-section}.
\qeds

\paragraph{Acknowledgments.}
The second author thanks OpenAI for free access to its models under the ChatGPT for Academic Researchers program.
We used AI (GPT-6.3 Astra) at all stages of this work.

{\sloppy
\def\emph{\textit}
\printbibliography[heading=bibintoc]

@article {ambrose1956,
    AUTHOR = {Ambrose, W.},
     TITLE = {Parallel translation of {R}iemannian curvature},
   JOURNAL = {Ann. of Math. (2)},
  FJOURNAL = {Annals of Mathematics. Second Series},
    VOLUME = {64},
      YEAR = {1956},
     PAGES = {337--363},
      ISSN = {0003-486X},
   MRCLASS = {53.00},
  MRNUMBER = {102841},
MRREVIEWER = {I.\ Z.\ Rozenknop},
       DOI = {10.2307/1969978},
       %URL = {https://doi.org/10.2307/1969978},
}

@article {grong2016,
    AUTHOR = {Grong, E.},
     TITLE = {Submersions, {H}amiltonian systems, and optimal solutions to the rolling manifolds problem},
   JOURNAL = {SIAM J. Control Optim.},
  FJOURNAL = {SIAM Journal on Control and Optimization},
    VOLUME = {54},
      YEAR = {2016},
    NUMBER = {2},
     PAGES = {536--566},
      ISSN = {0363-0129,1095-7138},
   MRCLASS = {49K15 (37J60 53A17 70E18 93B27)},
  MRNUMBER = {3465422},
MRREVIEWER = {Yacine\ Chitour},
       DOI = {10.1137/15M1008919},
       %URL = {https://doi.org/10.1137/15M1008919},
}

@article {hebda1994,
    AUTHOR = {Hebda, J.},
     TITLE = {Metric structure of cut loci in surfaces and {A}mbrose's problem},
   JOURNAL = {J. Differential Geom.},
  FJOURNAL = {Journal of Differential Geometry},
    VOLUME = {40},
      YEAR = {1994},
    NUMBER = {3},
     PAGES = {621--642},
      ISSN = {0022-040X},
   MRCLASS = {53C20},
  MRNUMBER = {1305983},
MRREVIEWER = {Sheila Carter},
       %URL= {http://projecteuclid.org/euclid.jdg/1214455780},
}

@article {hebda2010,
    AUTHOR = {Hebda, J.},
     TITLE = {Heterogeneous {R}iemannian manifolds},
   JOURNAL = {Int. J. Math. Math. Sci.},
  FJOURNAL = {International Journal of Mathematics and Mathematical
              Sciences},
      YEAR = {2010},
     PAGES = {Art. ID 187232, 7},
      ISSN = {0161-1712,1687-0425},
   MRCLASS = {53C20 (58D17)},
  MRNUMBER = {2629586},
MRREVIEWER = {Donal\ Hurley},
       DOI = {10.1155/2010/187232},
       %URL= {https://doi.org/10.1155/2010/187232},
}

@article {itoh,
    AUTHOR = {Itoh, J.},
     TITLE = {The length of a cut locus on a surface and {A}mbrose's
              problem},
   JOURNAL = {J. Differential Geom.},
  FJOURNAL = {Journal of Differential Geometry},
    VOLUME = {43},
      YEAR = {1996},
    NUMBER = {3},
     PAGES = {642--651},
      ISSN = {0022-040X},
   MRCLASS = {53C20 (28A75)},
  MRNUMBER = {1412679},
MRREVIEWER = {James J. Hebda},
       %URL= {http://projecteuclid.org/euclid.jdg/1214458326},
}

@book{ardoy,
    AUTHOR = {Angulo Ardoy, P.},
     TITLE = {Cut and conjugate points of the exponential map, with applications},
      NOTE = {Thesis (Ph.D.)--Universidad Aut{\'o}noma de Madrid},
      YEAR = {2014},
        %  archivePrefix = {arXiv},
   % eprint       = {1411.3933},
   % primaryClass = {math.AP},
       %URL= {https://arxiv.org/abs/1411.3933},
}

@article {petrunin2026,
    AUTHOR = {Petrunin, A.},
     TITLE = {A gallery of open problems in geometry that keep me puzzled and amused},
   JOURNAL = {Arnold Math. J.},
  FJOURNAL = {Arnold Mathematical Journal},
    VOLUME = {12},
      YEAR = {2026},
    NUMBER = {3},
     PAGES = {102--121},
      ISSN = {2199-6792,2199-6806},
   MRCLASS = {00A27 (00A08 51-02 57-02)},
  MRNUMBER = {5143751},
}
\fussy
}

\end{document}